\documentclass[11pt,a4paper,reqno]{amsart}
\usepackage[width=150mm,height=230mm,centering,headsep=6mm,headheight=14pt]{geometry}
\usepackage{amsmath,amssymb,mathtools}
\usepackage{microtype,needspace}
\usepackage[hidelinks,bookmarksnumbered]{hyperref}
\hypersetup{
  pdftitle={Counterexamples to the Artinian Geller conjecture in characteristic zero},
  pdfsubject={Algebraic K-theory and commutative algebra},
  pdfkeywords={Artinian Geller conjecture, relative K2, Kahler differentials, self-associated points}}
\allowdisplaybreaks[1]
\numberwithin{equation}{section}
\newtheorem{theorem}{Theorem}[section]
\newtheorem{lemma}[theorem]{Lemma}
\newtheorem{proposition}[theorem]{Proposition}
\newtheorem{corollary}[theorem]{Corollary}
\theoremstyle{definition}
\newtheorem{example}[theorem]{Example}
\theoremstyle{remark}
\newtheorem{remark}[theorem]{Remark}
\newcommand{\Q}{\mathbb Q}
\newcommand{\C}{\mathbb C}
\newcommand{\F}{\mathbb F}
\newcommand{\m}{\mathfrak m}
\newcommand{\n}{\mathfrak n}
\newcommand{\kk}{\Omega^1_{k/\Q}}
\newcommand{\absd}[1]{\Omega^1_{#1/\Q}}
\newcommand{\reld}[1]{\Omega^1_{#1/k}}
\newcommand{\dd}{\mathrm d}
\newcommand{\dk}{\mathrm d_k}
\newcommand{\dual}{^{\vee}}
\newcommand{\T}{^{\mathsf T}}
\newcommand{\Ha}{\mathcal H}
\newcommand{\Hr}{\mathcal L}
\newcommand{\ev}{\operatorname{ev}}
\newcommand{\Span}{\operatorname{span}}
\newcommand{\Sym}{\operatorname{Sym}}
\newcommand{\trdeg}{\operatorname{trdeg}}
\newcommand{\coker}{\operatorname{coker}}
\newcommand{\im}{\operatorname{im}}
\newcommand{\diag}{\operatorname{diag}}
\newcommand{\jet}[1]{k[t]/(t^{#1})}
\newcommand{\doi}[1]{\href{https://doi.org/#1}{\texttt{doi:#1}}}
\newcommand{\arxiv}[1]{\href{https://arxiv.org/abs/#1}{\texttt{arXiv:#1}}}

\title[Counterexamples to the Artinian Geller conjecture]
{Counterexamples to the Artinian Geller conjecture in characteristic zero}
\author[Yubin Gao]{Yubin Gao}
 \address{School of Mathematics and statistics, Shaanxi Normal University}
 \email{gaoyb@snnu.edu.cn}
\date{}

\begin{document}
\begin{abstract}
Let $k$ be an algebraically closed field of characteristic zero.
We construct a local subalgebra of a product of sixteen copies of
$\jet{3}$ for which the induced map on Quillen $K_2$ is injective,
although the maximal ideal needs eight generators. The construction
works over every such $k$ of transcendence degree at least $28$ over
$\Q$, in particular over $\C$, and persists at every truncation order
$N\geq 3$. For products of cubic truncations we give a criterion for
injectivity that also applies to ungraded embeddings. We prove that
a local counterexample in this class needs at least eight generators
and sixteen factors. We give a normal form at sixteen factors and
show that every eight-generator example projects isomorphically
onto one of these. The proof uses the absolute differentials of
an orthogonal matrix and the incidence matrix of the Fano plane.
\end{abstract}
\maketitle
\markboth{The Artinian Geller conjecture in characteristic zero}{Counterexamples to the Artinian Geller conjecture}

\section{Introduction}\label{sec:intro}

Geller's conjecture \cite{Geller} predicts that a one-dimensional
Noetherian local domain $R$ with fraction field $F$ is regular if
$K_2(R)\to K_2(F)$ is injective. Krishna \cite{KrishnaPre,Krishna}
formulated a finite-dimensional analogue. We consider the version
in \cite[p.~2, Conjecture (AGC)]{KrishnaPre}.

\smallskip
\noindent\textbf{Artinian Geller conjecture.}
\textit{Let $A\subseteq B$ be finite-dimensional algebras over an
algebraically closed field $k$ of characteristic zero. Suppose every
ideal of $B$ is principal. If $K_2(A)\to K_2(B)$ is injective, then
every ideal of $A$ is principal.}
\smallskip

Throughout, $k$ is algebraically closed of characteristic zero,
rings are commutative with identity, homomorphisms preserve the
identity, and $K_2$ denotes Quillen's second $K$-group. An algebra
whose ideals are all principal is called a \emph{principal ideal
algebra}. In finite dimension over $k$ these are precisely products
of the rings $D_N=\jet{N}$. We call the local factors of the target
its branches and write
\[
  B_{s,N}=\prod_{i=1}^{s} k[t_i]/(t_i^N).
\]
The following family disproves the conjecture.

\begin{theorem}\label{thm:main}
Suppose $\trdeg_{\Q}k\geq 28$. There are sixteen vectors
$p_i=(p_{ia})_{a=1}^8$ in $k^8$ such that, for every $N\geq3$, the
standard graded subalgebra
\[
 A_N=k[x_1,\ldots,x_8]\subset B_{16,N},\qquad
 x_a=(p_{ia}t_i)_{i=1}^{16},
\]
is local of embedding dimension eight and the map
$K_2(A_N)\to K_2(B_{16,N})$ is injective. Its Hilbert series is
\begin{equation}\label{eq:hilbert}
  1+8z+15z^2+16\sum_{j=3}^{N-1}z^j .
\end{equation}
Moreover, the map on absolute differentials is injective, whereas
the kernel on differentials over $k$ has dimension $28$ and is
concentrated in degree two.
\end{theorem}

For $N=3$ this gives a $24$-dimensional algebra in a
$48$-dimensional principal ideal algebra. The source has a unique
maximal ideal $\m$ with $\m^3=0$ and $\dim_k\m/\m^2=8$.
For example, one can take
$k=\overline{\Q(u_1,\ldots,u_{28})}$ for independent indeterminates
$u_i$, or choose the parameters directly in $\C$. Over
$\overline{\Q}$ the conjecture holds by Proposition~\ref{prop:algebraic}.

Two rank conditions explain the numbers in Theorem~\ref{thm:main}. The first is a surjectivity condition on the gradients
of cubic forms. The second asks that certain differentials of the
coordinates of the points $p_i$ be independent. Together they
yield sharp bounds, even if the given embedding does not preserve
a grading.

\begin{theorem}\label{thm:bounds}
Let $(A,\m)$ be a local $k$-subalgebra of $B_{s,3}$. Suppose that
$A$ is not a principal ideal algebra and $K_2(A)\to K_2(B_{s,3})$
is injective. Put $e=\dim_k\m/\m^2$. Then
\[
                        e\geq8,\qquad s\geq16.
\]
If $s=16$, then $e=8$. If $e=8$, then $\dim_k A=24$,
$\trdeg_{\Q} k\geq28$, and some projection onto sixteen branches
is injective on $A$ and induces an injection on $K_2(A)$.
Up to an automorphism of the target, the projected algebra has
the form given in Theorem~\ref{thm:main} with $N=3$ and the
parameters of Section~\ref{sec:construction}.
\end{theorem}

\subsection*{Why the base field matters}
The Artinian Berger conjecture of Corti\~nas, Geller and Weibel
\cite{CGW} uses the map $\reld{A}\to\reld{B}$ in place of the map on
$K_2$. They proved their conjecture for local algebras with
$\m^3=0$ \cite[Theorem~2.11]{CGW}. The result for standard graded algebras is due to
Corti\~nas, Krongold and Solern\'o \cite[Introduction and
Theorem~2.1]{CK}.
Our examples fall within the latter class for every $N$.
The distinction between the two conjectures can already be seen
on a single alternating form. On the $i$th branch we have
\begin{equation}\label{eq:opening}
 x_a\,\dd x_b-x_b\,\dd x_a
 \longmapsto
 t_i^2(p_{ia}\,\dd p_{ib}-p_{ib}\,\dd p_{ia}).
\end{equation}
The right side vanishes over $k$. In the absolute differential
module its coefficient belongs to $\kk$, and its contribution
can survive even after quotienting by exact forms. Bloch's theorem
\cite{Bloch} makes this calculation relevant to $K_2$.

We take the columns $p_i$ from two orthonormal bases of $k^8$ for
the standard symmetric bilinear form. Such configurations have a
classical interpretation as self-associated sets of points in
$\mathbb P^7$ \cite[Theorem~8.1]{EP}. The parametrization of
orthogonal matrices by skew-symmetric matrices is also familiar in
this setting \cite[\S4]{Stevens}. Here the unique
linear relation on the quadratic evaluations of the sixteen points
extracts precisely $28$ independent differentials from
\eqref{eq:opening}. To control degree three we specialize the matrix
of a gradient map at a Hadamard matrix. Its decisive blocks are
incidence matrices of the Fano plane. The specialization is made
only in this rank calculation.

\subsection*{Scope and organization}
The examples use a product target. The assertion for a single
truncated polynomial ring, and the original question for
one-dimensional local domains, are separate problems. For the
role of Artinian quotients in the latter problem see
\cite{Krishna,Morrow}. Sections~\ref{sec:bloch} and \ref{sec:graded}
develop the differential calculation.
Section~\ref{sec:criterion} gives the exact criterion for cubic
truncations. Section~\ref{sec:construction} proves
Theorem~\ref{thm:main}. Sections~\ref{sec:lower} and \ref{sec:normal}
prove Theorem~\ref{thm:bounds}, including the normal form in the
case of equality.

\section{Relative \texorpdfstring{$K_2$}{K2} and absolute differentials}\label{sec:bloch}

We retain the hypotheses on $k$ from the introduction. Tensor
products, dimensions and duals without subscripts are taken over $k$.
We write $\Omega_R=\absd R$ and $\Omega_k=\kk$. The symbols $\dd$
and $\dk$ denote the universal derivations over $\Q$ and over $k$,
respectively. Since $R$ is a $\Q$-algebra, differentials over
$\mathbb Z$ agree with those over $\Q$.

\subsection{Local factors and split extensions}
Every finite-dimensional $k$-algebra is a product of local Artinian
algebras, each with residue field $k$. A local factor $(R,\n)$ is a
principal ideal algebra precisely when $\dim\n/\n^2\leq1$.
Necessity follows by considering $\n$ itself. If this dimension
is zero, Nakayama's lemma gives $R=k$. If it is one, a lift $t$
of a basis generates $\n$. Successive reduction modulo
the powers of $\n$ expresses every element as a polynomial in $t$.
If $N$ is the least positive integer with $t^N=0$, a relation of
lower degree would give $t^j$ times a unit equal to zero for some
$j<N$. Hence $R\simeq D_N$. The assertion for products follows
because ideals of a finite product are products of ideals.

Write $K_j(R,I)$ for the relative groups of the map $R\to R/I$.
When the quotient homomorphism has a ring section, the map
$K_{j+1}(R)\to K_{j+1}(R/I)$ is onto. The long exact sequence then
identifies the relative group with the kernel in degree $j$.
For $(R,\n)$ as above the constants split the residue map, giving
\begin{equation}\label{eq:kdecomp}
              K_2(R)=K_2(k)\oplus K_2(R,\n).
\end{equation}
If $R$ embeds in a product of $s$ local factors with residue field
$k$, each component map carries $\n$ into the corresponding
maximal ideal, since $\n$ is nilpotent. On the first summand of
\eqref{eq:kdecomp} the map is the diagonal $K_2(k)\to K_2(k)^s$.
Thus it suffices to study the relative summands. Here we use that
algebraic $K$-theory preserves finite products.

\begin{theorem}[Bloch]\label{thm:bloch}
Let $R$ be a commutative $\Q$-algebra, let $I$ be nilpotent, and
suppose that $R/I$ is local and $R\to R/I$ admits a ring section.
There is a natural isomorphism of abelian groups
\begin{equation}\label{eq:bloch}
  K_2(R,I)\ \simeq\
  \frac{\ker(\Omega_R\longrightarrow\Omega_{R/I})}{\dd I}.
\end{equation}
\end{theorem}

We use \cite[Theorem~0.1]{Bloch}, also recalled in
\cite[\S1, p.~881]{GT}. In particular \eqref{eq:bloch} is an
isomorphism for relative Quillen $K_2$ without tensoring the
group with $\Q$. We apply it separately to the local factors,
with the natural sections given by constants. The denominator
$\dd I$ is an additive subgroup. In general it is not stable
under multiplication by $k$.

\subsection{Representatives in the kernel of Euler contraction}
Suppose $R=\bigoplus_{j\geq0}R_j$ is a finite-dimensional graded
algebra, $R_0=k$, and $\n=\bigoplus_{j>0}R_j$. Give $\dd f$ the
degree of $f$ for homogeneous $f$, so $\dd c$ has degree zero for
$c\in k$. These rules define gradings on both differential modules.
Let $E$ be the $k$-derivation with $E(f)=jf$ if $f\in R_j$.
Contraction with $E$ sends $a\,\dd b$ to $aE(b)$, and has the
same formula for $\dk$. We use the notation
\begin{align*}
 \Ha_j(R)&=\ker\big((\Omega_R)_j\xrightarrow{\iota_E} R_j\big),\\
 \Hr_j(R)&=\ker\big((\reld R)_j\xrightarrow{\iota_E} R_j\big).
\end{align*}

\begin{lemma}\label{lem:euler}
There is an additive isomorphism
\[
        K_2(R,\n)\simeq\bigoplus_{j>0}\Ha_j(R)
\]
functorial for graded $k$-algebra homomorphisms. For $j>0$ the
map $\Hr_j(R)\to(\reld R)_j/\dk R_j$ is an isomorphism of
$k$-vector spaces.
\end{lemma}
\begin{proof}
The degree-zero part of $\Omega_R$ is $\Omega_k$, as follows
either from a graded presentation or from the inclusion and
projection of $k$. Thus the numerator of \eqref{eq:bloch} is the
sum of the positive degree pieces. In degree $j>0$ send $\omega$ to
\begin{equation}\label{eq:normalizer}
          \omega-j^{-1}\dd(\iota_E\omega).
\end{equation}
Since $\iota_E(\dd f)=jf$ for $f\in R_j$, this representative has
zero contraction and is unchanged if $\omega$ is replaced by
$\omega+\dd f$. Conversely an exact form of degree $j$ with zero
contraction is zero. Graded maps commute with $E$, proving
functoriality. The same calculation with $\dk$ is $k$-linear.
\end{proof}

For the target branches one has
\begin{equation}\label{eq:branch}
   \Omega_{D_N}=(D_N\otimes\Omega_k)
           \oplus \big(k[t]/(t^{N-1})\big)\,\dd t.
\end{equation}
Indeed, the relation $\dd(t^N)=Nt^{N-1}\dd t$ involves no
coefficient differentials. Hence for $1\leq j<N$ the summand
$\Ha_j(D_N)$ is $t^j\Omega_k$, since contraction sends
$t^{j-1}\dd t$ to $t^j$. The differential module is zero in degrees
$j\geq N$. In particular
\begin{equation}\label{eq:targetrel}
              K_2(D_N,(t))\simeq
                    \bigoplus_{j=1}^{N-1}t^j\Omega_k .
\end{equation}
The formulas include $N=1$ with an empty sum.

\subsection{An elementary nonvanishing test}
We will use the following observation also for ungraded rings.
The map $\n/\n^2\to\reld R\otimes_R k$ given by $x\mapsto\dk x$
is an isomorphism when the residue field is $k$. An inverse is
induced by the derivation $r\mapsto r-\bar r\bmod\n^2$, where
$\bar r$ is the residue of $r$ viewed in $k\subset R$.

\begin{lemma}\label{lem:exterior}
If $x,y\in\n$ have linearly independent classes in $\n/\n^2$,
then $y\,\dd x$ represents a nonzero class in $K_2(R,\n)$.
\end{lemma}
\begin{proof}
An absolute exact form becomes exact after passage to differentials
over $k$. The exterior derivative of $y\,\dk x$ is
$\dk y\wedge\dk x$. Its image in
$\bigwedge^2(\n/\n^2)$ is nonzero. Since the exterior derivative of
an exact form is zero, \eqref{eq:bloch} proves the assertion.
\end{proof}

\begin{proposition}\label{prop:algebraic}
If $k$ is algebraic over $\Q$, the Artinian Geller conjecture holds.
\end{proposition}
\begin{proof}
Here $\Omega_k=0$ by separability. By \eqref{eq:targetrel} the
relative group of each principal local factor of $B$ is zero.
Suppose a local factor of $A$ has embedding dimension
at least two. The class supplied by Lemma~\ref{lem:exterior} on that
factor, extended by zero on the others, vanishes in $K_2(B)$. Indeed,
each map from a product into a local factor of $B$ factors through
one source factor, by considering idempotents. This contradicts
injectivity. All local factors of $A$ are therefore principal.
\end{proof}

\section{The differential calculation for standard graded algebras}
\label{sec:graded}

Let $R$ be finite-dimensional and standard graded over $k$. Thus
$R_0=k$ and $V=R_1$ generates $R$. Write $W=R_2$,
$S_V=\Sym V$ and $I=\ker(S_V\to R)$. We denote a basis of $V$ by
$X_1,\ldots,X_e$ when viewed as polynomial variables, and its
images in $R$ by $x_1,\ldots,x_e$. For $F\in S_V$ the image in $R$
is written $F(x)$. The multiplication map $\Sym^2 V\to W$ induces
a linear map
\begin{equation}\label{eq:cubicD}
 D_R:\Sym^3 V\longrightarrow W\otimes V,\qquad
 F\longmapsto\sum_{a=1}^e (\partial_a F)(x)\otimes X_a .
\end{equation}
This map is intrinsic. It is the universal differential of a cubic
over $k$ followed by the quotient on its quadratic coefficients.
In particular it depends only on multiplication in degrees one
and two.

\subsection{The part over the ground field}

\begin{proposition}\label{prop:rel}
For every such $R$ one has
\[
  \Hr_1(R)=0,\qquad \Hr_2(R)\simeq\bigwedge\nolimits^2V,\qquad
  \Hr_3(R)\simeq\coker D_R .
\]
The middle isomorphism sends $X_a\wedge X_b$ to
$x_a\dk x_b-x_b\dk x_a$. The graded module $\bigoplus_{j>0}\Hr_j(R)$
is generated over $R$ by these alternating forms. Consequently,
if $D_R$ is onto, then $\Hr_j(R)=0$ for every $j\geq3$.
\end{proposition}

\begin{proof}
The presentation of $\reld R$ is the quotient of
$R\otimes V$ by the submodule generated by
$\sum_a(\partial_a F)(x)\otimes X_a$ for $F\in I$.
In degree one contraction is the identity on $V$. In degree two,
use Lemma~\ref{lem:euler} and first work in $V\otimes V$.
The relations from $I_2$ and the forms $\dk R_2$ together give
precisely the image of
\[
    \Sym^2V\longrightarrow V\otimes V,\qquad
    XY\longmapsto X\otimes Y+Y\otimes X.
\]
The quotient is the alternating part. Under the usual exterior
projection an alternating tensor maps to twice the corresponding
exterior product. Since $2$ is invertible, the indicated map is
an isomorphism.

In degree three the generators form $W\otimes V$. After taking
the quotient by $\dk R_3$, the gradients of \emph{all} cubics are
imposed, since the cubics in $I_3$ already give relations. The only
other possible relations come from $L\,\dk F$ for $L\in V$ and
$F\in I_2$. In $R\otimes V$ we have
\[
              L\,\dk F=\dk(LF)-F\,\dk L=\dk(LF)
\]
where the coefficients are reduced in $R$. Hence these relations
already lie in $\im D_R$. This proves the formula for $\Hr_3(R)$
without a hypothesis on $R_3$.

Finally take $\eta=\sum_a L_a(x)\dk x_a\in\Hr_j(R)$ for $j\geq2$,
where $L_a$ has degree $j-1$. Set $F=\sum_a X_aL_a$.
The contraction condition says $F(x)=0$. Euler's formula for each
$L_a$ gives
\begin{equation}\label{eq:generate}
 j\eta=\dk(F(x))+
       \sum_{a,b}(\partial_bL_a)(x)
       \big(x_b\dk x_a-x_a\dk x_b\big).
\end{equation}
Indeed, the sum of the terms containing $x_b\dk x_a$ contributes
$(j-1)\eta$, and the other terms combine with $\dk(F(x))$ to
give $\eta$. The first term on the right of \eqref{eq:generate}
vanishes. This proves generation. If $\Hr_3(R)=0$, multiplication by
every $x_a$ kills every degree-two generator. Since $R$ is standard
graded, all higher pieces vanish as well.
\end{proof}

\subsection{Lifting the calculation to absolute differentials}

\begin{lemma}\label{lem:trans}
Assume that $R$ embeds as a $k$-algebra in a finite product $B$
of truncated polynomial rings over $k$. No compatibility with the
grading is required. Then there are exact sequences
\begin{align}
 0&\longrightarrow R\otimes\Omega_k\longrightarrow
       \Omega_R\longrightarrow\reld R\longrightarrow0,
       \label{eq:trans}\\
 0&\longrightarrow R_j\otimes\Omega_k\longrightarrow
       \Ha_j(R)\longrightarrow\Hr_j(R)\longrightarrow0
       \qquad (j>0).\label{eq:transE}
\end{align}
\end{lemma}
\begin{proof}
Transitivity gives right exactness of \eqref{eq:trans}. The composite
\[
          R\otimes\Omega_k\longrightarrow\Omega_R
                           \longrightarrow\Omega_B
\]
is the tensor inclusion into $B\otimes\Omega_k$ followed by the
inclusion of a direct summand, by \eqref{eq:branch} on each factor.
This proves left exactness. Both maps in \eqref{eq:trans} respect
the grading of $R$. Contraction with the Euler derivation factors
through $\reld R$, since $E$ kills $k$. Thus every homogeneous lift of
a member of $\Hr_j(R)$ has zero contraction. This proves
\eqref{eq:transE}.
\end{proof}

In particular $\Ha_1(R)=V\otimes\Omega_k$. After fixing the given
basis of $V$, we have a direct sum decomposition
\begin{equation}\label{eq:abs2}
 \Ha_2(R)=(W\otimes\Omega_k)\oplus
          \bigoplus_{a<b} k\,\alpha_{ab},\qquad
 \alpha_{ab}=x_a\,\dd x_b-x_b\,\dd x_a.
\end{equation}
Indeed, the $\alpha_{ab}$ lift the basis of $\Hr_2(R)$ in
Proposition~\ref{prop:rel}. The splitting in \eqref{eq:abs2}
uses the chosen basis. For instance, for $c\in k$,
\[
 (cx)\,\dd y-y\,\dd(cx)
       =c(x\,\dd y-y\,\dd x)-xy\,\dd c .
\]
The last term explains why the intrinsic map in the next section
takes values in a quotient.

\begin{remark}\label{rem:top}
Let $R$ satisfy the hypotheses of Lemma~\ref{lem:trans} and
put $\n=R_+$. If $R_3=0$, \eqref{eq:transE} gives
$\Ha_3(R)=(\Omega_R)_3\simeq\coker D_R$.
The relation $\n^3=0$ alone does not force this component to vanish.
For example, if $R=k[X,Y]/(X,Y)^3$, then $W\otimes V$ has
dimension six, while the four columns of $D_R$ are independent.
Indeed, composing the gradient with multiplication into
$\Sym^3 V$ (before passing to $R_3$) gives three times the
identity, since $W=\Sym^2 V$. Thus the third component has
dimension two. In the opposite
direction, if $R_3\ne0$ and $D_R$ is surjective, it is the
relative contraction kernel in degree three that vanishes.
The exact forms and the coefficient differentials still have to
be taken into account.
\end{remark}

\section{A criterion for products of cubic truncations}\label{sec:criterion}

Let $A\subseteq B_{s,3}$ be a local $k$-subalgebra, with maximal
ideal $\m$. Put $J=\prod_i(t_i)$. Reduction of each component map to
$k$ gives the residue map of $A$, so $\m=A\cap J$ and $\m^3=0$.
Choose a $k$-linear complement $V$ to $W=\m^2$ in $\m$. This gives
an internal standard grading
\[
             A=k\oplus V\oplus W
\]
because $V^2$ spans $W$ and $\m W=0$. The inclusion in $B_{s,3}$
may have terms of degree two on $V$. Write
\begin{equation}\label{eq:pq}
    v\longmapsto(p_i(v)t_i+q_i(v)t_i^2)_{i=1}^{s}
                   \qquad(v\in V),
\end{equation}
where $p_i,q_i\in V\dual$. Define $P:V\to k^s$ by
$P(v)=(p_i(v))_i$. Under the identification $V\simeq\m/\m^2$,
this is the map $\m/\m^2\to J/J^2$. Products in $\m$ show that
$W$ identifies with the image of
\[
 \ev_2:\Sym^2 V\longrightarrow k^s,\qquad
                  F\longmapsto (F(p_i))_{i=1}^s ,
\]
where $J^2$ is identified with $k^s$ by taking the coefficients of
$t_i^2$. In particular $W$ depends only on the $p_i$.

\subsection{Two linear maps}
In this notation the intrinsic map~\eqref{eq:cubicD} is
\begin{equation}\label{eq:evalD}
 D:\Sym^3 V\longrightarrow W\otimes V,\qquad
 F\longmapsto\sum_a\big((\partial_a F)(p_i)\big)_i\otimes X_a .
\end{equation}
A second map records the coefficient differentials. Define
\begin{align}
 \Phi:\bigwedge\nolimits^2 V&\longrightarrow
                   (k^s/W)\otimes\Omega_k,\label{eq:phi}\\
 v\wedge w&\longmapsto
     \left[\big(p_i(v)\,\dd p_i(w)-p_i(w)\,\dd p_i(v)\big)_i\right].
          \notag
\end{align}
This formula is alternating and $k$-bilinear in the quotient.
For example, replacing $v$ by $cv$ adds to $c$ times the original
expression the term $-(p_i(v)p_i(w))_i\otimes\dd c$, which lies in
$W\otimes\Omega_k$. This proves that $\Phi$ is intrinsic.

\Needspace{13\baselineskip}
\begin{theorem}\label{thm:criterion}
Suppose $e=\dim V\geq2$. The map $K_2(A)\to K_2(B_{s,3})$ is
injective if and only if all three conditions hold.
\begin{enumerate}
\item[\textup{(i)}] $P$ is injective.
\item[\textup{(ii)}] $D$ is surjective.
\item[\textup{(iii)}] $\Phi$ is injective.
\end{enumerate}
More precisely, if \textup{(i)} holds, the chosen grading gives an
isomorphism of additive groups
\begin{equation}\label{eq:exactkernel}
  \ker\big(K_2(A)\longrightarrow K_2(B_{s,3})\big)
              \ \simeq\ \ker\Phi\ \oplus\ \coker D .
\end{equation}
In particular, the coefficients $q_i$ do not affect injectivity.
\end{theorem}

\begin{proof}
Suppose $0\ne y\in\ker P$. Choose $x\in V$ independent of $y$.
The form $y\,\dd x$ represents a nonzero class by
Lemma~\ref{lem:exterior}. On branch $i$ the element $y$ is a
multiple of $t_i^2$, and the differential of $x$ is
\[
 p_i(x)\,\dd t_i+t_i\,\dd p_i(x)
    +2q_i(x)t_i\,\dd t_i+t_i^2\,\dd q_i(x).
\]
Since $t_i^3=t_i^2\,\dd t_i=0$, the product vanishes. This proves
the necessity of (i).

Assume from now on that $P$ is injective. By
\eqref{eq:kdecomp} and Lemma~\ref{lem:euler} we may use the unique
representatives in $\Ha_1(A)\oplus\Ha_2(A)\oplus\Ha_3(A)$.
There are no higher pieces, since $\Omega_A$ is generated by
$\Omega_k$ and the differentials of elements of $V$.
As the given inclusion may be ungraded, we compute the images of
these representatives before passing to the quotient by exact forms.

\smallskip
\noindent\emph{Degree one.}
An element $\theta_1\in V\otimes\Omega_k$ maps into the coefficient
summands of \eqref{eq:branch}, with coefficients of $t_i$ given by
$(P\otimes1)\theta_1$. It can also contribute to the coefficients of
$t_i^2$. No other degree contributes to $t_i$.

\smallskip
\noindent\emph{Degree two.}
The summand $W\otimes\Omega_k$ maps by inclusion into the
coefficients of $t_i^2$. For the other summand of \eqref{eq:abs2},
write $p_{ia}=p_i(x_a)$ and $q_{ia}=q_i(x_a)$. On branch $i$ one has
\begin{equation}\label{eq:tail}
   \alpha_{ab}\longmapsto
       t_i^2(p_{ia}\,\dd p_{ib}-p_{ib}\,\dd p_{ia}).
\end{equation}
The terms in $t_i\,\dd t_i$ cancel by antisymmetry, and every term
involving a $q_{ia}$ or its differential contains either
$t_i^2\,\dd t_i$ or $t_i^3$. After quotienting the coefficient space
by $W\otimes\Omega_k$, the map on this summand is exactly $\Phi$.

\smallskip
\noindent\emph{Degree three.}
By Remark~\ref{rem:top} this component is $\coker D$. It is
represented by sums $\sum u_a\,\dd x_a$ with $u_a\in W$.
All have zero image, by the calculation with $y\,\dd x$ above.

\smallskip
Each image just computed already lies in the kernel of target
Euler contraction. By the uniqueness in Lemma~\ref{lem:euler},
a sum of them represents zero if and only if that sum is zero as an
absolute form. Its coefficients of $t_i$ first give $\theta_1=0$.
For any alternating component in $\ker\Phi$ there is exactly one
correction from $W\otimes\Omega_k$ that cancels its image. This
identifies the degree-two part of the kernel with $\ker\Phi$.
The entire degree-three part maps to zero.
This proves \eqref{eq:exactkernel}.
\end{proof}

\subsection{A consequence for longer truncations}
For a spanning family $p_i\in V\dual$, let $R_N(p)$ be the image
of the graded homomorphism
\begin{equation}\label{eq:RN}
   \Sym V\longrightarrow B_{s,N},\qquad
            v\longmapsto\big(p_i(v)t_i\big)_i,\qquad N\geq3 .
\end{equation}
Its first two homogeneous parts are $V$ and $W=\im\ev_2$,
independent of $N$. Thus \eqref{eq:evalD} and \eqref{eq:phi} are
defined for the whole family.

\Needspace{8\baselineskip}
\begin{proposition}\label{prop:allN}
If $D$ is surjective, then for every $N\geq3$ the kernel on
$K_2$ of the inclusion $R_N(p)\subset B_{s,N}$ is additively
isomorphic to $\ker\Phi$. When $\Phi$ is injective the map on
absolute differentials is also injective. The kernel on
differentials over $k$ is $\bigwedge^2V$ in degree two and zero
in every other degree.
\end{proposition}

\begin{proof}
Put $R=R_N(p)$. All maps here preserve the grading. By
Proposition~\ref{prop:rel} and Lemma~\ref{lem:trans},
\[
                \Ha_j(R)=R_j\otimes\Omega_k
                           \quad\text{for all }j\geq3 .
\]
This space injects into the target by \eqref{eq:branch}, as
does $\Ha_1(R)$. The computation in degree two in
Theorem~\ref{thm:criterion} applies unchanged, since
\eqref{eq:tail} holds for homogeneous linear parametrizations in
every truncation. This proves the assertion about $K_2$.

Any absolute form that maps to zero has contraction zero because
$R\to B_{s,N}$ is injective and commutes with the Euler derivations.
In positive degrees it therefore belongs to the kernel just
computed, and the degree-zero part maps diagonally. This gives
the assertion about absolute forms. Over $k$, the same argument
puts the kernel inside $\bigoplus_j\Hr_j(R)$, and
\eqref{eq:opening} shows that all the degree-two generators of that
module map to zero. Proposition~\ref{prop:rel} finishes the proof.
\end{proof}

\section{Sixteen directions in dimension eight}\label{sec:construction}

We construct a configuration for which $D$ is an isomorphism
and $\Phi$ is injective. We check the rank of $D$ by specialization and
compute $\Phi$ by differentiating the parameters.

\subsection{The quadratic relation}
Index a basis of $V$ and its dual basis by the additive group
$G=\F_2^3$, with a fixed total order. Choose a square root of $8$
in $k$ and put
\[
  H=\frac{1}{\sqrt8}\big((-1)^{a\cdot b}\big)_{a,b\in G},
\]
where the dot product in the exponent is computed in $\F_2$.
The characters $\chi_s(b)=(-1)^{s\cdot b}$ satisfy
$\sum_b\chi_s(b)=8$ for $s=0$ and zero otherwise. In particular
$HH\T=I_8$.

Let $S$ be an $8\times8$ skew-symmetric matrix with entries $s_{ab}$
above the diagonal. For the construction, choose these $28$ entries
algebraically independent over $\Q$. Define
\begin{equation}\label{eq:cayley}
       C(S)=(I-S)(I+S)^{-1},\qquad Q=C(S)H .
\end{equation}
The determinant of $I+S$ has constant term one, so the inverse
exists at this tuple of parameters. Since $(I+S)\T=I-S$ and the
two matrices commute, $C(S)C(S)\T=I$ and $QQ\T=I$.

Take $p$ to be the columns of
\begin{equation}\label{eq:pointmatrix}
                  [\,I_8\mid Q\,].
\end{equation}
The first eight columns are the dual basis vectors $e_a$ and the
last eight are denoted by $q_b$. In particular $P$ is injective.
The sixteen points have distinct projective directions. Indeed,
every entry of $Q$ is nonzero at $S=0$, and so remains nonzero
for algebraically independent parameters. No column of $Q$ can
then be proportional to a coordinate vector, and the columns
of each block are a basis. For $z\in k^{16}$ set
\[
         \ell(z)=\sum_{i=1}^{8} z_i-\sum_{i=9}^{16} z_i .
\]
Since $\sum_a e_ae_a\T=\sum_b q_bq_b\T=I_8$,
$\ell$ vanishes on every quadratic evaluation. Thus
\begin{equation}\label{eq:upper}
      W\subseteq\ker\ell,\qquad
      \dim(W\otimes V)\leq15\cdot8=120=\dim\Sym^3 V .
\end{equation}

\subsection{Cubic gradients and the Fano plane}

\begin{lemma}\label{lem:fano}
For the configuration \eqref{eq:pointmatrix}, one has $W=\ker\ell$
and $D:\Sym^3 V\to W\otimes V$ is an isomorphism. The same holds
when $S=0$.
\end{lemma}
\begin{proof}
Regard the matrix of $D$ as a matrix with $128$ rows and $120$
columns by using the fixed ambient space $k^{16}\otimes V$.
Its entries are rational functions of the $s_{ab}$, regular at
$S=0$, with coefficients algebraic over $\Q$. A maximal minor
nonzero at $S=0$ remains nonzero at every tuple algebraically
independent over $\Q$, since algebraic extension of the ground
field preserves algebraic independence. This use of the ambient
space avoids choosing a basis for a varying evaluation image.

Specialize to $S=0$, so $Q=H$. In the two blocks $k^8\oplus k^8$
of $k^{16}$ define
\[
 u_a=\left(e_a,\tfrac18\mathbf1\right),\qquad
 v_s=\left(0,\tfrac18(\chi_s(b))_{b\in G}\right)\quad(s\ne0).
\]
Here $\mathbf1$ denotes the all-ones vector of the indicated size.
We have $\ev_2(X_a^2)=u_a$ and
$\ev_2(X_bX_c)=v_{b+c}$ whenever $b\ne c$. These fifteen vectors
span $W$ and are independent, by projection onto the first block
and then orthogonality of the nontrivial characters in the second.

First take the $64$ monomials $X_a^2X_b$ with $a,b\in G$.
Modulo the subspace spanned by the $v_s\otimes X_c$, their
gradients are respectively
\[
 \begin{cases}
     u_a\otimes X_b,&a\ne b,\\
     3u_a\otimes X_a,&a=b .
 \end{cases}
\]
They therefore form a basis modulo that subspace. The other
$\binom83=56$ monomials have distinct indices and satisfy
\begin{equation}\label{eq:squarefree}
 D(X_aX_bX_c)=v_{b+c}\otimes X_a+
              v_{a+c}\otimes X_b+v_{a+b}\otimes X_c .
\end{equation}

For each $h\in G$, collect the unordered triples with $a+b+c=h$
and the basis vectors $v_s\otimes X_{h+s}$ with $s\ne0$.
Equation~\eqref{eq:squarefree} respects this decomposition.
The translation
\[
         \{a,b,c\}\longmapsto\{a+h,b+h,c+h\}
\]
is a bijection from the triples in this block to the triples of
distinct nonzero vectors of $G$ whose sum is zero. Indeed,
$a+h=b+c\ne0$, and applying the translation twice is the identity.
The translated triples are precisely the sets of nonzero vectors
in the two-dimensional subspaces of $\F_2^3$. These are the seven
lines of the Fano plane. The basis vector indexed by $s$ occurs
in \eqref{eq:squarefree} exactly when the corresponding line
contains the point $s$.

For example, label the seven nonzero binary vectors by their integer
values $1,\ldots,7$. The seven triples for $h=0$ are
\[
    123,\quad145,\quad167,\quad246,\quad257,\quad347,\quad356 ,
\]
where $123$ stands for $\{1,2,3\}$. With lines as rows and points
as columns the incidence matrix is
\[
 M=\begin{pmatrix}
 1&1&1&0&0&0&0\\
 1&0&0&1&1&0&0\\
 1&0&0&0&0&1&1\\
 0&1&0&1&0&1&0\\
 0&1&0&0&1&0&1\\
 0&0&1&1&0&0&1\\
 0&0&1&0&1&1&0
 \end{pmatrix}.
\]
Each point belongs to three lines, and each pair of distinct points
lies on a unique line. Consequently
\[
       M\T M=2I_7+\mathbf1\mathbf1\T,\qquad
       (\det M)^2=2^6\cdot9 .
\]
All eight blocks are invertible in characteristic zero. The
squarefree columns have rank $56$, so the full rank is $64+56=120$.
Now \eqref{eq:upper} proves both assertions at the specialization
and at the algebraically independent tuple.
\end{proof}

\subsection{The coefficient differentials}
We next compute $\Phi$ for an arbitrary parameter matrix $S$
in the chart \eqref{eq:cayley}. For a matrix over $k$, $\dd$ acts
entrywise with values in $\Omega_k$. In particular
$\dd(Q\T)=(\dd Q)\T$.

\begin{lemma}\label{lem:congruence}
Let $Q=C(S)H$ with $S\T=-S$ and $I+S$ invertible, and suppose
that $W=\ker\ell$. Identify $k^{16}/W$ with $k$ by $\ell$.
Then
\begin{align}
  \Phi(X_a\wedge X_b)&=-2\Gamma_{ab},&
  \Gamma&=Q\,\dd(Q\T)
        =2(I+S)^{-1}(\dd S)(I-S)^{-1}.
                  \label{eq:gamma}
\end{align}
In particular $\Phi$ is injective if and only if the $28$ entries
$s_{ab}$, $a<b$, are algebraically independent over $\Q$.
\end{lemma}
\begin{proof}
The first eight columns have constant entries, so their contribution
to \eqref{eq:phi} is zero. From the other eight columns we obtain
\[
       -\sum_j\big(Q_{aj}\,\dd Q_{bj}-Q_{bj}\,\dd Q_{aj}\big)
       =-(\Gamma_{ab}-\Gamma_{ba}).
\]
Differentiating $QQ\T=I$ gives $\Gamma=-(\dd Q)Q\T=-\Gamma\T$.
Since $\dd H=0$ and $C(S)=2(I+S)^{-1}-I$,
\[
    \dd Q=-2(I+S)^{-1}(\dd S)(I+S)^{-1}H .
\]
Right multiplication by $-Q\T$ gives \eqref{eq:gamma}. Put
$U=(I+S)^{-1}$. On skew-symmetric matrices the operator
$Z\mapsto2UZU\T$ is invertible over $k$. Thus the upper triangular
entries of $\Gamma$ and those of $\dd S$ are related by an
invertible $28\times28$ scalar matrix.

For completeness, a finite family $b_1,\ldots,b_m$ in a field $k$
of characteristic zero is algebraically independent over $\Q$
exactly when the forms $\dd b_i$ are $k$-linearly independent.
An independent family extends to a transcendence basis. The
corresponding partial derivations of the rational function field
extend to $k$ by separability and distinguish the forms.
Conversely, an element algebraic over a maximal independent
subfamily has differential in the span of the differentials of
that subfamily, by differentiating its separable minimal polynomial.
This finishes the proof.
\end{proof}

\subsection{Higher evaluations and the Hilbert function}

\begin{lemma}\label{lem:higher}
Suppose a spanning family $p_1,\ldots,p_s\in V\dual$ in dimension
at least two has a unique relation on quadratic evaluations up to
scalars. If each coefficient of the relation is nonzero and no
$p_i$ is zero, the evaluation map $\ev_j:\Sym^jV\to k^s$ is onto
for every $j\geq3$.
\end{lemma}
\begin{proof}
Write $\lambda=(\lambda_i)$ for the relation and suppose $c=(c_i)$
annihilates all cubic evaluations. Evaluating products of a linear
form $v$ and a quadric shows that $(c_i p_i(v))_i$ is a multiple of
$\lambda$ for every $v\in V$. Hence all functionals
$c_ip_i/\lambda_i$ are equal. A nonzero common functional would
force the whole family to be proportional, contradicting the
spanning assumption. Thus $c=0$ and $\ev_3$ is onto. Choose
$v\in V$ with every $p_i(v)\ne0$, possible over the infinite field
$k$. Multiplication by $v$ acts by an invertible diagonal matrix
on evaluation vectors, proving the remaining assertions by induction.
\end{proof}

\begin{proof}[Proof of Theorem~\ref{thm:main}]
Use \eqref{eq:pointmatrix} and put $A_N=R_N(p)$.
The algebra has degree-zero part $k$ and nilpotent positive part,
so it is local. The first eight columns give eight independent
generators modulo the square of its maximal ideal.
Lemmas~\ref{lem:fano} and \ref{lem:higher} give
\eqref{eq:hilbert}, since in degree $j<N$ the homogeneous part of
$A_N$ is the image of $\ev_j$. By Lemmas~\ref{lem:fano}
and \ref{lem:congruence}, $D$ is onto and $\Phi$ is injective.
Proposition~\ref{prop:allN} yields the three assertions concerning
$K_2$ and the two differential modules. In particular the
relative differential kernel has dimension $\binom82=28$.
\end{proof}

\begin{example}[Specialization of the parameters]\label{ex:zero}
Set $S=0$ and keep the same field $k$. The algebra defined by
$[I_8\mid H]$ still has Hilbert series \eqref{eq:hilbert} and its
cubic gradient map is still an isomorphism. Now every coordinate
is algebraic over $\Q$, so $\Phi=0$. Proposition~\ref{prop:allN}
identifies the kernel on $K_2$ with the additive group of
$\bigwedge^2 k^8$, even when $k=\C$. In both configurations the
kernel on differentials over $k$ is the same size. This example
isolates the effect of differentiating the parameter values.
\end{example}

\section{Sharp bounds for cubic truncations}\label{sec:lower}

We return to an arbitrary local inclusion $A\subseteq B_{s,3}$
as in Theorem~\ref{thm:bounds}. Use the notation of
Section~\ref{sec:criterion}. In particular $e=\dim V\geq2$.
Theorem~\ref{thm:criterion} allows us to assume that $P$ and $\Phi$
are injective and $D$ is surjective. Thus the $p_i$ span $V\dual$.

\subsection{Discarding redundant directions}
Select one representative for each nonzero projective direction
$[p_i]$, and denote the number of representatives by $m$. After a
permutation we take them to be $p_1,\ldots,p_m$. Let $W'$ be the
quadratic evaluation image on these $m$ coordinates.

\begin{lemma}\label{lem:discard}
Projection to the $m$ selected factors is injective on $A$ and
induces an injection on $K_2(A)$. Moreover $W'$ has dimension
$\dim W<m$.
\end{lemma}
\begin{proof}
If $p_i=c_ip_{j(i)}$ for a chosen $p_{j(i)}$, each quadratic
evaluation on branch $i$ is $c_i^2$ times that on branch $j(i)$.
If $p_i=0$ it vanishes. The resulting linear map
$L:k^m\to k^s$, given by these rules and the identity on the
chosen coordinates, is a section of projection. We have
$W=L(W')$. The selected $p_i$ span $V\dual$, so comparison of
constant, linear and quadratic coefficients in succession proves
injectivity on $A$. The projected gradient map is onto, being
obtained by applying $W\to W'$ to the coefficient space.

For $c,u,v\in k$ one has
\[
           (cu)\,\dd(cv)-(cv)\,\dd(cu)
                   =c^2(u\,\dd v-v\,\dd u).
\]
Consequently the original map $\Phi$ is the composite of the
projected map $\Phi'$ with the inclusion induced by $L$ on the
quotients tensored with $\Omega_k$. Thus $\Phi'$ is injective.
Theorem~\ref{thm:criterion} applies to the projected embedding,
irrespective of its quadratic coefficients. Finally
$\bigwedge^2 V\ne0$, so injectivity of $\Phi'$ forces $W'\ne k^m$.
\end{proof}

Represent each point $p_i$ by the symmetric rank-one matrix $p_ip_i\T$
in a fixed basis. A vector $\lambda$ annihilates all quadratic
evaluations exactly when $\sum_i\lambda_i p_ip_i\T=0$, as is seen by
testing the monomials $X_aX_b$. By Lemma~\ref{lem:discard} there is
such a nonzero relation among the $m$ selected points.

\Needspace{9\baselineskip}
\subsection{A minimal quadratic dependence}

\begin{proposition}\label{prop:minimal}
Choose any relation with inclusion-minimal nonempty support $I$
among the selected points. Write $b=|I|$ and
$r=\dim\Span\{p_i:i\in I\}$. Then
\begin{equation}\label{eq:inequalities}
              2r\leq b,\qquad
              (b-1)r\leq\binom{r+2}{3}.
\end{equation}
In particular $r\geq8$ and $b\geq16$.
\end{proposition}
\begin{proof}
Set $U=\Span\{p_i:i\in I\}\subseteq V\dual$. The points have distinct
projective directions and are nonzero, so $r\geq2$. With respect to
a basis of $U$, write $P_I$ for the matrix of size $r\times b$ whose
columns are the $p_i$ for $i\in I$. Our relation gives
\[
      P_I\,\diag(\lambda_i:i\in I)\,P_I\T=0 .
\]
All $\lambda_i$ on the support are nonzero. The row space of $P_I$
is therefore contained in its orthogonal complement for a
nondegenerate symmetric form on $k^b$. Since its dimension is $r$,
we obtain $r\leq b-r$.

Let $W_I$ be the image of quadratic evaluation restricted to $I$.
Its dimension is $b-1$. Indeed, if the space of relations on $I$
had dimension at least two, a nonzero linear combination could
be chosen to vanish at one index of $I$, contradicting minimality.
The map $V\to U\dual$ is restriction of linear functions on
$V\dual$. It and $W\to W_I$ are both surjective. The composite
\[
    \Sym^3 V\xrightarrow{D} W\otimes V
                       \longrightarrow W_I\otimes U\dual
\]
is therefore onto. It factors through $\Sym^3(U\dual)$. To see
this, extend a basis of $U$ to one of $V\dual$. Restricting a cubic
to $U$ sets the remaining variables to zero, which commutes with
taking its partial derivatives in the first $r$ variables.
These derivatives are exactly those retained by the displayed
projection. The dimension of $\Sym^3(U\dual)$ gives the second
inequality in \eqref{eq:inequalities}.

Combining the two inequalities gives
\[
  (2r-1)r\leq \frac{r(r+1)(r+2)}{6},
        \qquad\text{hence}\qquad (r-1)(r-8)\geq0 .
\]
As $r\geq2$, the result follows.
\end{proof}

We conclude that $e\geq r\geq8$ and $s\geq m\geq b\geq16$.
If $s=16$, all inequalities concerning the number of points are
equalities, so the support is the whole list. It spans $V\dual$
and $2r\leq16$. Thus $e=r=8$ and $\dim W=15$.

\subsection{Rigidity in embedding dimension eight}
To obtain the converse extremal statement, one must rule out
the possibility that adding new directions allows the map $\Phi$
to be injective with fewer independent coefficient differentials.
The cubic gradient map rules out these extra directions.

\begin{proposition}\label{prop:seventeen}
If $e=8$, there are exactly sixteen distinct nonzero projective
directions among the $p_i$. Moreover $\dim W=15$ and
$\trdeg_{\Q}k\geq28$.
\end{proposition}
\begin{proof}
Since $D$ is onto, $8\dim W\leq\binom{10}{3}=120$. On the other
hand Proposition~\ref{prop:minimal} gives $\dim W\geq b-1\geq15$.
Hence $\dim W=15$ and $D$ is an isomorphism. Every subset of at
most fifteen selected points gives independent quadratic
evaluations, since a dependence would contain a smaller minimal
support than is allowed by Proposition~\ref{prop:minimal}.

Suppose that seventeen distinct directions can be chosen. Relabel
them $p_1,\ldots,p_{17}$. Their quadratic evaluation image has
dimension fifteen, and the space of relations has dimension two.
Any sixteen of these points carry a relation of full support on
those sixteen. They span $V\dual$ by Proposition~\ref{prop:minimal}.
Choose a basis $\lambda,\mu$ of the two-dimensional relation
space with $\lambda_i\ne0$ for every $i$. This is possible since
no coordinate vanishes identically on the relation space and
$k$ is infinite. Set
\[
                 a_i=\mu_i/\lambda_i,\qquad
                 T=\diag(a_1,\ldots,a_{17}).
\]
The scalars $a_i$ are pairwise distinct. An equality $a_i=a_j$
would make $\mu-a_i\lambda$ a nonzero relation supported at most
on the other fifteen points.

Let $C$ be the row space of the $8\times17$ matrix of these
columns. Use the nondegenerate pairing
$\langle u,v\rangle=\sum_i\lambda_i u_i v_i$ on $k^{17}$. The
two quadratic relations imply
\[
            C+TC\subseteq C^\perp,\qquad
            \dim C=8,\quad \dim C^\perp=9 .
\]
For $j\geq0$ let $C_j$ consist of the $u\in C$ satisfying
$T^a u\in C$ for $0\leq a\leq j$. If $u\in C_{j-1}$, then
$T^ju\in TC\subseteq C^\perp$. The extra condition for $C_j$
is the vanishing of the image of $T^ju$ in the one-dimensional
space $C^\perp/C$. It follows that $\dim C_j\geq8-j$ for
$0\leq j\leq7$. Choose $0\ne u\in C_7$.

The vectors $u,Tu,\ldots,T^7u$ form a basis of $C$. Indeed, if $u$
had support of size $d\leq8$, the first $d$ of these vectors would
span the entire coordinate space on its support, by the Vandermonde
determinant. This would put a coordinate vector in $C$, contrary to
$\lambda_i\ne0$ and $C\subseteq C^\perp$. With more than eight
indices in the support, the same Vandermonde argument gives
independence of the eight vectors. No column is zero, so in this
basis all $u_i$ are nonzero. After changing coordinates the chosen
points have the form
\[
                    u_i(1,a_i,a_i^2,\ldots,a_i^7)\T .
\]
In coordinates $X_0,\ldots,X_7$ consider the nonzero cubic
\[
       F=\det\begin{pmatrix}
         X_0&X_1&X_2\\
         X_1&X_2&X_3\\
         X_2&X_3&X_4
       \end{pmatrix}.
\]
It contains $X_0X_2X_4$ with coefficient one. At each of the
seventeen points the matrix has rank one, so every cofactor
vanishes. Thus all first derivatives of $F$ vanish there.
But the projection of $W$ onto these seventeen coordinates is
an isomorphism onto its image, since both dimensions are fifteen.
The projected $D$ is therefore still injective. The cubic $F$
contradicts this injectivity.

There are exactly sixteen directions. On the projected algebra
of Lemma~\ref{lem:discard} the space $k^{16}/W'$ has dimension
one. The injection $\Phi'$ has source of dimension $28$, so
$\dim_k\Omega_k\geq28$. The differentials of a transcendence
basis of $k/\Q$ are a basis of $\Omega_k$ by the separability
argument in Lemma~\ref{lem:congruence}. This proves the claimed
bound on transcendence degree.
\end{proof}

\Needspace{23\baselineskip}
\section{A normal form at the sharp bound}\label{sec:normal}

For a local counterexample with sixteen branches, the first-order
data determine the embedding up to changes of branch parameters. This also explains
why the transcendence degree in Theorem~\ref{thm:main} is forced
in the extremal cases. The statement below concerns the existence
of a normal form. It makes no uniqueness assertion for the
parameters or the ordering of the points.

\begin{theorem}\label{thm:normal}
Let $A$ be a local $k$-subalgebra of $B_{16,3}$ of embedding
dimension at least two. The following conditions are equivalent.
\begin{enumerate}
\item[\textup{(a)}] $K_2(A)\longrightarrow K_2(B_{16,3})$ is injective.
\item[\textup{(b)}] After permuting the branches and applying
changes of parameter $t_i\mapsto c_it_i+b_it_i^2$ with $c_i\ne0$,
the image of $A$ equals $R_3(p)$ from \eqref{eq:RN}, where $p$ is the
list of columns of
\[
        [\,I_8\mid (I-S)(I+S)^{-1}H\,]
\]
for a skew-symmetric $S$ whose strictly upper triangular entries
are algebraically independent over $\Q$.
\end{enumerate}
\end{theorem}

\begin{proof}
Condition (b) implies (a) by Theorem~\ref{thm:main} and functoriality
under isomorphisms. Assume (a). The bounds in
Section~\ref{sec:lower} give $e=8$ and $\dim W=15$, with a unique
quadratic relation up to scalars
\begin{equation}\label{eq:normalrel}
                  \sum_{i=1}^{16}\lambda_i p_i p_i\T=0
                  \qquad(\lambda_i\ne0).
\end{equation}
We perform the changes in three steps.

\smallskip
\noindent\emph{Removing the quadratic coefficients.}
Use the lifts of \eqref{eq:pq}. The automorphism
$t_i\mapsto t_i+b_it_i^2$ replaces $q_i$ by $q_i+b_ip_i$ and
fixes the first-order data and $J^2$. Since the $p_i$ span
$V\dual$ and each $\lambda_i$ is nonzero, we can choose $b_i\in k$
satisfying
\[
          \sum_i\lambda_i b_i p_i=-\sum_i\lambda_i q_i
                               \quad\text{in }V\dual .
\]
Then, for every $v\in V$, the new vector of quadratic coefficients
lies in $\ker\lambda=W$, with $\lambda$ viewed as a functional on
$k^{16}$. It is thus the vector of an element of $\m^2$. Subtracting
that element from the lift of $v$ gives homogeneous linear lifts
inside the same transformed algebra. These lifts still generate the
algebra, since their products span $\m^2$.

\smallskip
\noindent\emph{Normalizing the relation.}
Reorder the columns so that the first eight form a basis.
Choose $c_i\in k^\times$ with $c_i^2=\lambda_i$ for $i\leq8$ and
$c_i^2=-\lambda_i$ for $i>8$. This uses algebraic closedness of $k$.
Scaling the parameter on branch $i$ by $c_i$ replaces its column
by $c_i p_i$. Equation~\eqref{eq:normalrel} now says that the
sum of the first eight outer products equals the sum of the
last eight. Changing the basis of the generators makes the first
eight columns the identity. The other eight columns form a
matrix $Q$ with $QQ\T=I$. In these coordinates the evaluation
space is $\ker\ell$.

\smallskip
\noindent\emph{Choosing Cayley coordinates.}
We may change the signs of the last eight columns independently.
There is a diagonal sign matrix $E$ for which
$\det(I+QEH\T)\ne0$. Indeed,
\[
                     \det(I+QEH\T)=\det(I+EH\T Q).
\]
The right side is of degree at most one in each diagonal sign
and has constant term one, by multilinearity in the rows. Its
average over all $2^8$ sign choices is one. Replace $Q$ by $QE$
for one such choice. The matrix $U=QH\T$ is orthogonal and $I+U$
is invertible. Define
\[
                 S=(I-U)(I+U)^{-1}.
\]
Using $U\T=U^{-1}$ gives $S\T=-S$.
Also $I+S=2(I+U)^{-1}$ and $U=(I-S)(I+S)^{-1}$.
We have reached \eqref{eq:cayley}.

All target changes have been $k$-algebra automorphisms, and the
basis changes have left the generated algebra unchanged. Thus
Theorem~\ref{thm:criterion} still gives injectivity of $\Phi$ in
the final coordinates. Lemma~\ref{lem:congruence} forces the $28$
entries above the diagonal of $S$ to be algebraically independent.
\end{proof}

\Needspace{7\baselineskip}
\begin{proof}[Proof of Theorem~\ref{thm:bounds}]
Proposition~\ref{prop:minimal} gives both lower bounds, and the
argument following it proves that $s=16$ forces $e=8$. If $e=8$,
Proposition~\ref{prop:seventeen} gives $\dim W=15$ and the
transcendence-degree bound. Thus $\dim A=1+8+15=24$.
Lemma~\ref{lem:discard} gives the required projection and
Theorem~\ref{thm:normal} gives its normal form.
\end{proof}

\subsection{Additional branches}
We can describe the freedom left by the projection in
Theorem~\ref{thm:bounds}. Fix $A_3\subset B_{16,3}$ in the normal
form of Theorem~\ref{thm:normal}, with generators $x_a$ and columns
$p_i$ as in Section~\ref{sec:construction}.

\begin{corollary}\label{cor:graph}
Every local counterexample in $B_{s,3}$ of embedding dimension eight
is, up to an automorphism of the target, the graph over such an $A_3$ of
$s-16$ $k$-algebra homomorphisms $A_3\to D_3$. These maps are
precisely the assignments
\[
          x_a\longmapsto c\,p_{ia}t+b_at^2
               \qquad(1\leq a\leq8),
\]
where $1\leq i\leq16$ and $c,b_1,\ldots,b_8\in k$ are arbitrary.
Conversely all such graphs are counterexamples.
\end{corollary}
\begin{proof}
After applying Theorem~\ref{thm:bounds}, projection identifies the
given algebra with $A_3$. The other component maps then give the
graph description. For any $k$-algebra map $A_3\to D_3$, adjoining
its graph to the given embedding preserves injectivity on $K_2$
by projection onto the first sixteen factors.
Proposition~\ref{prop:seventeen} therefore forces its linear
coefficient vector to be zero or a multiple of an existing
column. Conversely, a quadratic relation $F$ evaluates under the
displayed assignment to $c^2F(p_i)t^2=0$, and all terms of
degree at least three vanish. There are no linear relations, and
the defining ideal is homogeneous. This proves that every such
assignment gives a homomorphism. Projection onto the first sixteen coordinates proves the converse
for any number of additional factors.
\end{proof}

\subsection{Dependence on the field}
\begin{corollary}\label{cor:threshold}
For an algebraically closed field $k$ of characteristic zero the
following are equivalent.
\begin{enumerate}
\item[\textup{(i)}] $\trdeg_{\Q}k\geq28$.
\item[\textup{(ii)}] There is a local counterexample to the
Artinian Geller conjecture with target $B_{16,3}$.
\item[\textup{(iii)}] There is a local counterexample of embedding
dimension eight with target $B_{s,3}$ for some $s$.
\end{enumerate}
\end{corollary}
\begin{proof}
Theorem~\ref{thm:main} gives (i) $\Rightarrow$ (ii), and
Theorem~\ref{thm:bounds} gives (ii) $\Rightarrow$ (iii)
$\Rightarrow$ (i).
\end{proof}

\Needspace{10\baselineskip}
\begin{remark}[Limits of the bounds]
The cubic truncation enters twice in the necessity proof. It makes
$J^2\,\dd J$ vanish in the target, and it makes every contribution
from the $q_i$ in \eqref{eq:tail} vanish. The proof of sufficiency
at higher orders uses homogeneous linear parametrizations instead.
In particular, Corollary~\ref{cor:threshold} concerns the two
extremal classes stated there. It leaves open whether smaller
positive transcendence degrees suffice in other dimensions or at
other truncation orders. It also leaves open the single-branch
version over fields with transcendental elements.
\end{remark}

\Needspace{24\baselineskip}

\end{document}